%% file: main.tex
\documentclass[10pt,twoside,reqno]{amsart}
\usepackage[all]{xy}
        \usepackage {amssymb,latexsym,amsthm,amsmath,mathtools,dsfont,mathrsfs}
        \usepackage{enumitem,color}

\usepackage[
  top=1in,
  bottom=1in,
  left=1.2in,
  right=1.2in
]{geometry}
\usepackage{makecell}
\usepackage{mathtools}

\usepackage{longtable}
\usepackage{framed}

\usepackage[backend=bibtex,backref=true,maxbibnames=999,doi=false,isbn=false,url=false
]{biblatex} 
\usepackage{float}
\usepackage{hyperref}
\long\def\symbolfootnote[#1]#2{\begingroup%
\def\thefootnote{\fnsymbol{footnote}}\footnote[#1]{#2}\endgroup}

\makeatletter
\def\imod#1{\allowbreak\mkern10mu({\operator@font mod}\,\,#1)}
\makeatother
\makeatletter
\renewcommand*\env@matrix[1][*\c@MaxMatrixCols c]{%
  \hskip -\arraycolsep
  \let\@ifnextchar\new@ifnextchar
  \array{#1}}
\makeatother
\usepackage[capitalize,nameinlink]{cleveref} 
\usepackage{comment} 
\usepackage{xcolor} 
\hypersetup{
    colorlinks,
    linkcolor={red!80!black},
    citecolor={green!80!black},
    urlcolor={blue!80!black}
}

\newtheorem{theorem}{Theorem}[section]
\newtheorem{lemma}[theorem]{Lemma}
\newtheorem{corollary}[theorem]{Corollary}

\newtheorem*{theorem*}{Theorem}
\theoremstyle{definition}
\newtheorem{definition}[theorem]{Definition}
\newtheorem{remark}[theorem]{Remark}
\newtheorem{example}[theorem]{Example}

\numberwithin{equation}{section}
\newcommand{\ignore}[1]{}

\newcommand{\mynote}[1]{}
\title[Maximal cliques in commuting graphs of symmetric groups]{Maximal cliques in commuting graphs of symmetric groups}
\author[Dilpreet Kaur]{Dilpreet Kaur}
\email{dilpreetkaur@iitj.ac.in}
\address{Indian Institute of Technology Jodhpur
N.H. 62, Nagaur Road, Karwar Jodhpur 342030
Rajasthan}
\author[Uday Bhaskar Sharma]{Uday Bhaskar Sharma}
\email{udaybhaskar.sharma@ddn.upes.ac.in}
\address{School of Advanced Engineering, UPES, Dehradun -248007, India}
\author[Pushpendra Singh]{Pushpendra Singh}
\email{pushpendra@iisermohali.ac.in}
\address{Indian Institute of Science Education and Research Mohali, Sector 81, Mohali 140306, India}
\thanks{}
\date{\today}
\subjclass[2020]{}
\begin{document}
\setcounter{section}{0}
\begin{abstract}
In this article, we study maximal cliques in the commuting graph $\mathcal {C} (S_n,C)$, where $C$ is a conjugacy class. We show this is the same as studying maximal $R$-cliques in the conjugation quandle ${\rm Conj}(S_n,C)$ and resolve some problems on properties of maximal $R$-cliques proposed in \cite{KMV26}.
\end{abstract}
\maketitle
\input{prelim}

\input{Sn}

\printbibliography
\end{document}

%% file: prelim.tex
\section{Introduction}
There are various graphs defined on groups that capture their structure from different perspectives. The survey article \cite{cameron2021graphs} provides a detailed description. One of the most commonly studied graphs on a group is the commuting graph. Let $G$ be a finite group and $X$ be a subset of $G$. The commuting graph $\mathcal{C}(G,X)$ is the simple undirected graph with vertex set $X$, and two distinct vertices $x,y\in X$ are adjacent if and only if they commute with each other.

Brauer and Fowler in \cite{BF} used the commuting graph defined on a group to study finite groups of even order, which was one of the remarkable achievements in the direction of the classification of simple groups. Later, Fischer also used commuting graphs to discover Fischer groups in \cite{Fischer}. In 1983, Bertram formally defined and used the term ``commuting graphs" in his article \cite{BE}. Since then, the commuting graph and its properties have been studied extensively.

In this article, we are interested in commuting graphs $\mathcal{C}(S_n, X)$ for symmetric groups, where $X$ is a conjugacy class in the group $ S_n$. The distance $d(x,y)$ between two vertices $x,y$ is the length of the shortest path connecting them. For $i\in \mathbb N$, the $i$th disc is the set $\Delta_i(x)=\{ y \in X\;;d(x,y)=i \}$. The connectivity, diameter, and $\Delta_i(x)$ of commuting graphs have been studied extensively when $X$ is a conjugacy class $C$. For example, the connectivity result for $\mathcal{C}(S_n,C)$ is given in \cite{Bun06}. The diameter and disc structure of $\mathcal{C}(S_n, C)$ for certain conjugacy classes is studied in \cite{BBPR03, BBHR09}. The same properties of $\mathcal{C}(G, C)$ for involution conjugacy classes of finite Coxeter groups, special linear groups, and sporadic simple groups are studied in \cite{BBPR03cox, BBPR04sl, BBHR07spo}, respectively.

A clique in an undirected graph is a subset of vertices where every two distinct vertices are connected by an edge. A maximal clique is the clique of the largest possible size in a graph. The clique number of a graph is defined as the total number of vertices in a maximal clique of the graph. In \cite{Iranmanesh2008}, the authors study the connectivity of the commuting graph of the symmetric and alternating groups. They also determine the diameter, clique number, girth, and a bound on the independence number of these graphs. They also study the commuting graphs $\mathcal{C}(S_n, X),$ with $X$ as the set of transpositions and the set of involutions, and show that the clique number of $\mathcal{C}(S_n, T_n)$ is $[\frac{n}{2}],$ where $T_n$ is the conjugacy class containing transpositions.

In this article, we compute the clique number of the commuting graph $\mathcal{C}(S_n, C),$ where $C$ is a conjugacy class of $S_n. $ The motivation to consider these commuting graphs and compute their clique numbers is to answer the following questions asked in \cite[Problem 5.22-5.25]{KMV26}. For the definitions of racks, $ R$-cliques, and their connection with cliques in commuting graphs of groups, see section \ref{section.prelim}.
\begin{enumerate}
    \item Do all maximal $R$-cliques in a finite connected rack have the same size?
    \item Do maximal $R$-cliques in a finite connected rack $Q$ partition $Q$?
    \item Does there exist a finite connected rack $Q$ and a maximal $R$-clique $S$ of $Q$ such that $|S|$ does not divide $|Q|$?
\item Does there exist a finite connected rack $Q>1$ and a maximal $R$-clique $S$ of $Q$ such that $|S|>|Q|/3$ (or even $|S| >|Q|/2$)?
\end{enumerate}

In section \ref{Sec.3}, we give examples to answer the first two problems negatively and for the third problem we show affirmatively. In section \ref{sec.4}, we give a partial negative answer for the fourth problem.

\section{Cliques and $R$-cliques}\label{section.prelim}

A quandle $(X,\triangleright)$ is an algebraic structure such that $x\triangleright x=x$ and $R_x: X \rightarrow X, y\mapsto y\triangleright x$ is automorphism for all $x\in X$. The conjugacy class $C$ of a group $G$ forms a quandle structure ${\rm Conj}(G,C)$ with binary operation $x\triangleright y=yxy^{-1}$. If we exclude the condition $x\triangleright x=x$, then $(X,\triangleright)$ is known as a rack.

The group ${\rm RMlt}(X)= \langle R_x\;; x\in X \rangle$ is known as right multiplication group. The quandle $(X,\triangleright)$ is called a connected quandle if the natural action of ${\rm RMlt}(X)$ on $X$ is a transitive group action. For a group $G$, with $x,y \in G$, we use $[x,y]=x^{-1}y^{-1}xy$ convention.

\begin{definition}
Let $(X,\triangleright)$ be a quandle. Define a relation on $X$, $x\sim y$ if and only if $[R_x,R_y]=1$. A subset $S$ of $X$ is called $R$-clique if $s_1\sim s_2$ for all $s_1,s_2 \in S$. We call $S$ a maximal $R$-clique if it is not contained in any other $R$-clique of $X$. This definition is introduced in \cite[Subsection 5.3]{KMV26}.
\end{definition}

We say $x,y\in C$, $R$-commute if $[R_x,R_y]=1$ where $R_x,R_y$ are right translation maps on ${\rm Conj}(S_n,C)$. Define $\Delta(C)=\{[x,y]=x^{-1}y^{-1}xy\;; x,y\in C\}$ and $C_G(C)=\{g\in G\;; gx=xg \text{ for every } x \in C\}$. We begin with the following result.

\begin{lemma}\label{rc1}
Let ${\rm Conj}(G,C)$ be the conjugation quandle. Then we have the following.
\begin{enumerate}[label=\normalfont(\roman*)]
\item
If $xy=yx$ then  $[R_x,R_y]=1$.
\item
$[R_x,R_y]=1$ if and only if $ [x,y] \in C_{G}(C)$.
\end{enumerate}
\end{lemma}

\begin{proof}
For (i), we compute  $[R_x,R_y](z)=R_x^{-1}R_y^{-1}R_xR_y(z)=x^{-1}y^{-1}xyzy^{-1}x^{-1}yx=[x,y]z[x,y]^{-1}=z$ for all $z\in {\rm Conj}(G,C)$. For part (ii), $[R_x,R_y]=1$ gives $[x,y]$ commutes with every $z\in C$ and so $[x,y] \in C_G(C)$. The converse follows straightforwardly.
\end{proof}

The above lemma implies that a clique of the commuting graph $\mathcal{C}(G,C)$ is an $R$-clique of ${\rm Conj}(G,C)$. We show, by the following example, that the converse need not hold.

\begin{example}
Let $D_{16}$ be dihedral group of order $16$ with presentation $\{r,s\;; r^8=s^2=1, srs^{-1}=r^{-1}\}$ and $C$ be the conjugacy class $\{s,sr^2,sr^4,sr^6\}$. Then $C$ is an $R$-clique of ${\rm Conj}(D_{16},C)$ but we see that $s$ and $sr^2$ do not commute.
\end{example}

\begin{lemma}
Let $\mathcal{C}(G,C)$ be a commuting graph; then the number of cliques containing $x$ is the same for all $x\in C$.
\end{lemma}

\begin{proof}
In $\mathcal C(G,C)$, we have $x\sim y$ if and only if $xy=yx$, where $x,y \in C$. Let $x,y\in C$ then there is $g\in G$ such that $y=gxg^{-1}$. Define the map $\phi_g: C\rightarrow C, z \mapsto gzg^{-1}$. Then we have $z\sim w$ if and only if $\phi_g(z)\sim \phi_g(w)$ for all $w,z\in \mathcal C(G,C)$. Thus $\phi_g$ is the graph automorphism. Let $S$ be a clique containing $x$. Then $\phi_g(S)=\{gsg^{-1}\;; s \in S\}$ is clique containing $y$ with $|\phi_g(S)|=|S|$. Conversely, conjugation by $g^{-1}$ to a clique containing $y$, gives clique containing $x$. Hence, the result follows.
\end{proof}

\begin{corollary}
For the commuting graph $\mathcal{C}(G,C)$, the set of sizes of cliques containing $x$ is the same for all $x\in C$.
\end{corollary}

\begin{lemma}
Let ${\rm Conj}(G,C)$ be a conjugation quandle; then the number of $R$-cliques containing $x$ is the same for all $x\in C$.
\end{lemma}

\begin{proof}
Let $x,y\in C$, then there is $g\in G$ such that $gxg^{-1}=y$. Define the map $\phi_g: C\rightarrow C, z \mapsto gzg^{-1}$. Then we have $\phi_g(u\triangleright v)=g(vuv^{-1})g^{-1}=(gvg^{-1})(gug^{-1})(gvg^{-1})^{-1}=\phi_{g}(u)\triangleright \phi_g(v)$. Thus $\phi_g$ is a quandle automorphism. We note that for a quandle automorphism $f$, we have $fR_uf^{-1}=R_{f(u)}$. So we have $[R_{\phi_g(u)},R_{\phi_g(v)}]=[\phi_gR_u\phi_g^{-1},\phi_gR_v\phi_g^{-1}]=\phi_g[R_u,R_v]\phi_g^{-1}$. This implies $[R_u,R_v]=1$ if and only if $[R_{\phi_{g}(u)},R_{\phi_g(v)}]=1$. Thus $S$ is an $R$-clique containing $x$ if and only if $\phi_g(S)$ is an $R$-clique containing $y$.
\end{proof}

\begin{corollary}\label{samesetrcliquesize}
For the conjugation quandle ${\rm Conj}(G,C)$, the set of sizes of $R$-cliques containing $x$ is the same for all $x\in C$.
\end{corollary}

\begin{lemma}\label{rcritlemma}
The set of cliques containing $x$ in $\mathcal{C}(G,C)$ is same as the set of $R$-cliques containing $x$ in ${\rm Conj}(G,C)$ if and only if $\Delta(C)\cap C_G(C)=\{1\}$.
\end{lemma}

\begin{proof}
For forward direction, let $u,v \in C$ with $[u,v] \in C_{G}(C)$. Using Lemma \ref{rc1} (ii), we get $\{u,v\}$ is $R$-clique. Now since $u,x \in C$ so $gug^{-1}=x$ for some $g\in C$. So $g\{u,v\}g^{-1}=\{x,gvg^{-1}\}$ is an $R$-clique. By assumption, it is also a clique in $\mathcal{C}(G,C)$. So we have $xgvg^{-1}=gvg^{-1}x$ which gives $uv=vu$ i.e. $[u,v]=1$ and so $\Delta(C)\cap C_{G}(C)=1$.

Conversely, suppose $\Delta(C)\cap C_{G}(C)=1$. For $u,v\in C$, from Lemma \ref{rc1}, we have $R_uR_v=R_vR_u$ if and only if $[u,v]\in C_{G}(C)$. Under the assumption, this implies $[u,v]=1$. So, under this assumption, two elements of $C$ commute if and only if they $R$-commute. Thus, a subset of $C$ is a clique if and only if it is an $R$-clique.
\end{proof}

\begin{corollary}\label{rcritcorollary}
Let $G$ be a finite group and $C$ be a conjugacy class in $ G$. If $\langle C \rangle$ is abelian or $Z(\langle C \rangle)=1$, then the set of cliques in $\mathcal{C}(G,C)$ is the same as the set of $R$-cliques in ${\rm Conj}(G,C)$.
\end{corollary}

\begin{proof}
If $\langle C \rangle$ is abelian, then $\Delta(C)=\{1\}$ and the result follows from Lemma \ref{rcritlemma}. Now let $[a,b]\in \Delta(C) \cap C_{G}(C)$. We note that $C_G(C)=C_G(\langle C \rangle)$. Also $[a,b]\in \langle C \rangle$. Therefore $[a,b]\in \langle C \rangle \cap C_G(\langle C \rangle)=Z(\langle C \rangle)=\{1\}$. Hence $[a,b]=1$ and the result follows from Lemma \ref{rcritlemma}.
\end{proof}

\begin{lemma}
Let $C$ be a nontrivial conjugacy class of the symmetric group $S_n$. Then the set of cliques containing $x$ in $\mathcal{C}(S_n,C)$ is same as the set of $R$-cliques containing $x$ in ${\rm Conj}(S_n,C)$.
\end{lemma}

\begin{proof}
The result follows from Corollary \ref{rcritcorollary}.
\end{proof}

%% file: Sn.tex
\section{Maximal cliques in commuting graphs}\label{Sec.3}

In this section, we begin by answering problem (3) affirmatively by providing an infinite family of conjugacy classes $C$ where the size of a maximal $R$-clique $S$ in ${\rm Conj}(S_n, C)$ does not divide the size of $C$. Consequently, this answers problem (2) in the negative, i.e., maximal $R$-cliques in a finite connected rack $Q$ need not partition $Q$. We begin with the following lemma.

\begin{lemma}\label{mcom}
Let $x,y\in S_n$ be $m$-cycles. Then $xy=yx$ if and only if ${\rm supp}(x)\cap {\rm supp}(y)=\phi$ or $y=x^s$ with ${\rm gcd}(s,m)=1$.
\end{lemma}

\begin{proof}
For an arbitrary $x\in S_n$, if $y\in C_{S_n}(x)$, then $y$ maps the support of a cycle in $x$ to the support of a cycle of the same length in $x$. Thus in our case, if ${\rm supp}(x) \cap {\rm supp}(y) \neq \phi$ then ${\rm supp}(x)={\rm supp}(y)$ and so $y=x^s$ with ${\rm gcd}(s,m)=1$. 
\end{proof}

\begin{theorem}\label{T1}
Let $C$ be a conjugacy class of $S_n, n\geq 5$ corresponding to partition $1^{n-m}m^{1}, m\geq 2$, then the size of maximal $R$-clique in ${\rm Conj}(S_n,C)$ is $\phi(m) \lfloor{\frac{n}{m}}\rfloor$.
\end{theorem}

\begin{proof}
An $R$-clique in ${\rm Conj}(S_n, C)$, using Lemma \ref{mcom}, consists of $m$-cycles with disjoint supports, and their respective powers which are coprime to $m$. The maximum number of pairwise disjoint subsets of $\{1,2,\ldots,n\}$, with each subset of size $m$, is $\lfloor{\frac{n}{m}}\rfloor$. Let these subsets be $S_1, S_2, \ldots, S_{\lfloor{n/m}\rfloor}$

For each $S_i$ for $1\leq i \leq \lfloor{\frac{n}{m}}\rfloor$: Let $e_i$ be a $m$-cycle with ${\rm supp}(e_i) = S_i$. Then $S = \{e_i^{s_i}: 1\leq i \leq \lfloor{\frac{n}{m}}\rfloor, {\rm gcd}(s_i, m) = 1\} $ is an $R$-clique in ${\rm Conj}(S_n, C)$ of size $\phi(m) \lfloor{\frac{n}{m}}\rfloor$.

Suppose $e$ is a $m$-cycle, such that $e \notin S$, and $e\sigma = \sigma e$ for all $\sigma\in S$. Then $e$ cannot be a power of one of the $e_i$'s. Suppose ${\rm supp}(e) \cap S_i = \emptyset$ for $1 \leq i \leq \lfloor{\frac{n}{m}}\rfloor$. Then we have $\lfloor{\frac{n}{m}}\rfloor + 1$ pairwise disjoint subsets of size $m$ in $\{1,2,\ldots, n\}$, which contradicts the maximality of $\lfloor{\frac{n}{m}}\rfloor$. 
    
Now ${\rm supp}(e) \cap S_i \neq \emptyset$ for some $i$. We may assume ${\rm supp}(e) \cap S_1 \neq \emptyset$. Also $e \cap (\{1,\ldots, n\} \setminus S_1) \neq \emptyset$. Suppose $a \in {\rm supp}(e_1)$ is such that $e(a) \notin{\rm supp}( e_1)$. Then $ee_1e^{-1}$ will be a $m$-cycle with $a$ replaced by $e(a)$, and some elements of ${\rm supp}(e_1)$. Thus $ee_1e^{-1} \neq e_1$. Hence $e$ doesn't commute with $e_1$. Thus $S\sqcup \{e\}$ cannot be an $R$-clique.  
\end{proof}

\begin{theorem}
Let $C$ be a conjugacy class of $S_n,n\geq 5$ corresponding to the partition $1^{n-3}3^1$ and $S$ be a maximal $R$-clique. Then $|S|\nmid |C|$ if and only if $n\equiv 1 \pmod 6$.
\end{theorem}

\begin{proof}
The size of the conjugacy class $C$ is $|C| = \displaystyle 2{n\choose 3} = \frac{n(n-1)(n-2)}{3}$. The size of maximal $R$-clique $S$ in $C$ using Theorem \ref{T1} is  $|S| = \displaystyle\phi(3)\left\lfloor\frac{n}{3}\right\rfloor = 2\left\lfloor\frac{n}{3}\right\rfloor$. 

For $n\equiv 0 \pmod 6$, i.e. $n=6m$, $m\geq 1$, we have $\displaystyle\left\lfloor\frac{n}{3}\right\rfloor = 2m $. So, $|S| = 2\times 2m = 4m$ and $|C|= 2m\times (n-1)\times (n-2)$, where $n-2$ is even, so $|S| \mid |C|$.

For $n\equiv 1 \pmod 6$, i.e. $n=6m+1$, $m\geq 1$, we have $\displaystyle\left\lfloor\frac{n}{3}\right\rfloor = 2m $. So, $|S| = 2\times 2m = 4m$ and $|C|= n\times 2m\times (n-2)$ where $n,n-2$ are odd, so $|S| \nmid |C|$.

When $n = 6m + 2$. Then $\displaystyle\left\lfloor\frac{n}{3}\right\rfloor = 2m = (n-2)/3$. Then $|C| = n(n-1)2m$ and $|S| = 2\times 2m = 4m$. As $2\mid n$, $|S| \mid |C|.$

When $n =6m +k$ for $k = 3,4,5$, we have $\lfloor{n/3}\rfloor = 2m + 1$. For any maximal $R$-clique, $S$ $|S| = 2(2m + 1).$ In this case $|C| = n(n-1)(n-2)/3$ will be $(2m + 1)$ times the remaining two numbers, which are either $n(n-2)$ or $(n-1)(n-2)$ or $n(n-1)$, each of which is even. In all the cases, we have $2(2m+1) \mid |C|$. In all the cases, $|S| \mid |C|$.

\end{proof}

\begin{theorem}
Let $C$ be a conjugacy class of $S_n,n\geq 5$ corresponding to the partition $1^{n-5}5^1$ and $S$ be a maximal $R$-clique. Then $|S|\nmid |C|$ if and only if $n\equiv 1,3 \pmod {20}$.
\end{theorem}

\begin{proof}
The size of the conjugacy class $C$ is $|C| = \displaystyle{n\choose 5}4! = \displaystyle\frac{n(n-1)(n-2)(n-3)(n-4)}{5}$. The size of maximal $R$-clique $S$ in $C$ using Theorem \ref{T1} is $|S| = \displaystyle \phi(5) \left\lfloor \frac{n}{5}\right\rfloor = 4\left\lfloor \frac{n}{5}\right\rfloor$. 

For $n \equiv 1\pmod {20}$, i.e. $n = 20m +1,~m\geq 1$, we have $\displaystyle \left\lfloor\frac{n}{5}\right\rfloor = 4m$. So, $|S|=4\times 4m = 16m$ and $|C| = n\times 4m (n-2)(n-3)(n-4)$, where $n, n-2$ and $n-4$ are odd, and $n-3 \equiv 2\pmod 4$. Thus $n\times 4m (n-2)(n-3)(n-4)$ is an odd multiple of $8m$. Hence $16m\nmid|C|$. 

For $n\equiv 3 \pmod {20}$, i.e. $n=20m+3,~m\geq 1$, we have $\displaystyle \left\lfloor\frac{n}{5}\right\rfloor = 4m$. So, $|S| = 16m$ and $|C| = n(n-1)(n-2)\times 4m (n-4)$, where $n, n-2$ and $n-4$ are odd, $n-1 \equiv 2 \pmod 4$. Thus $|C|$ is an odd multiple of $8m$. Hence, we have $16m \nmid|C|$.

For $n \equiv  0,2,4 \pmod {20}$, i.e. either $n$ or $n-2$ or $n-4$ equals $20m$, then $\displaystyle \left\lfloor\frac{n}{5}\right\rfloor = 4m$. So, $|S| = 16m$ and $|C|$ is an even multiple of $8m$. Hence, we have $16m \mid|C|$.

For, $n \equiv r \pmod {20}$, $5 \leq r<19$, we have $\displaystyle \left\lfloor \frac{n}{5}\right\rfloor = 4m + \lfloor{r/5}\rfloor$, where $1 \leq \lfloor{r/5}\rfloor \leq 3$. So $|S|= 4(4m + \lfloor{r/5}\rfloor)$. One of the factors of the $|C|$ is $(4m + \lfloor{r/5}\rfloor)$. The product of the remaining numbers will be a multiple of 4, thus $4(4m + \lfloor{r/5}\rfloor)\mid |C|$
\end{proof}

The following example answers the problem (1) negatively by showing the existence of maximal $R$-cliques of different sizes.

\begin{example} \label{egd}
Let $C$ be a conjugacy class of $S_{8}$ of partition type $1^2 2^3$. Let $x=(1,2)(3,4)(5,6)$. Then we can verify using \texttt{GAP} \cite{GAP4} that 

\[ S_1(x)= \{(1,2)(3,4)(5,6),(3,4)(5,6)(7,8),(1,2)(3,4)(7,8),(1,2)(5,6)(7,8)\}\]  

\[ S_2(x)=\{(1,2)(3,4)(5,6)\allowbreak,(3,4)(5,6)(7,8),(3,5)(4,6)(7,8),(3,6)(4,5)(7,8),(1,2)(3,5)(4,6),\allowbreak (1,2)(3,6)(4,5)\} \]  are maximal cliques containing $x$ of two distinct sizes.
\end{example}

The theorems below, together with Example \ref{egd}, give an infinite family of connected quandles containing maximal $R$-cliques of distinct sizes.

\begin{theorem}\label{extendfamily}
Let $C$ be a conjugacy class of cycle type $1^{m_ 1}\lambda_2^{m_2}\dots\lambda_k^{m_k}\lambda_0^1$, where $1 < \lambda_2 < \dots < \lambda_k,\lambda_0>1$, $(\lambda_0, \lambda_i) = 1$ for all $2 \leq i \leq k$ and $m_1<\lambda_0$ then a maximal $R$-clique in $C$ is of size $\phi(\lambda_0)m$, where $m$ is the size of a maximal $R$-clique in the conjugacy class of cycle type $1^{m_ 1} \lambda_2^{m_2}\dots \lambda_k^{m_k}$ in $S_{n-\lambda_0}$.
\end{theorem}

\begin{proof}
Let $e = e_1e''e_0 \in C$, where $e_1$ is of cycle type $1^{m_1}$ and $e''$ is of cycle type $\lambda_2^{m_2}\dots \lambda_k^{m_k}$, and $e_0$ is a $\lambda_0$-cycle. Denote the conjugacy class of cycle type $e_1e''$ in $S_{n-\lambda_0}$ by $C'$. 

We have $\displaystyle C_{S_n}(e) = S_{m_1} \times\left( \prod_{i=2}^k C_{S_{\lambda_im_i}}(e_i)\right) \times \langle e_0 \rangle$. If $\sigma \in C_{S_n}(e)$, then $\sigma = \sigma_1\sigma''\sigma_0$, $\sigma_1 \in S_{m_1}$, $\sigma'' \in \displaystyle\prod_{i=2}^kC_{S_{\lambda_i m_i}}(e_i)$  and $\sigma_0 = e_0^s$ for some $0\leq s\leq \lambda_0-1$.

We first show that $\sigma \in C_{S_n}(e) \cap C$ if and only if $\sigma = \sigma'\sigma_0$, where $\sigma' \in C' \cap C_{S_{n-\lambda_0}}(e_1e'')$ and $\sigma_0 = e_0^s$, $(s, \lambda_0) = 1$. For forward direction, let $e=e_1e''e_0$, $A={\rm supp}(e_0)$ and $B$ be its complement. Let $\sigma \in C \cap C_{S_n}(e)$ then $\sigma|_A=e_0^s$ with $0\leq s<\lambda_0$. Now $e_0^s$ consists of $d$ many $\frac{\lambda_0}{d}$-cycles where $d={\rm gcd}(s,\lambda_0)$. Now $1<d<\lambda_0$ is not possible because ${\rm gcd}(\lambda_0,\lambda_i)=1$ for all $2\leq i\leq k$ and $d=\lambda_0$ is not possible due to $m_1<\lambda_0$. So $d=1$ and ${\rm gcd}(s,\lambda_0)=1$. This further implies $\sigma|_B \in C'$ and commutes with $e_1e''$.
Conversely, every product $\sigma'e_0^s$ with $\sigma' \in C' \cap C_{S_n-\lambda_0}(e_1e'')$ and ${\rm gcd}(s,\lambda_0)=1$ belongs to $C$ and commutes with $e$.

Now we show that a subset $T$ is a maximal $R$-clique in $C'$ containing $e_1e''$ if and only if $\tilde{T}=\{ te_0^s\;; t\in T, {\rm gcd}(s,\lambda_0)=1 \}$ is a maximal $R$-clique in $C$ containing $e$. For forward direction, clearly, $\Tilde{T}$ is a subset of $C$ and $e_1e''e_0 \in C$. Now for $te_0^a,t'e_0^b \in \tilde{T}$, we have $(te_0^a)(t'e_0^b)=tt'e_0^ae_0^b=(t'e_0^b)(te_0^a)$. Thus $\tilde{T}$ is an $R$-clique. Now we prove $\tilde{T}$ is maximal. Suppose $y\in C$ commutes with every element of $\tilde{T}$, then $y$ commutes with $e$. So using previous claim, we get $y=t'e_0^b$ for some $t'\in C'\cap C_{S_{n-\lambda_0}}(e_1e'')$ and ${\rm gcd}(b,\lambda_0)=1$. Now for every $t\in T$, we have $te_0 \in \tilde{T}$. Since $y$ commutes with $te_0$ so we have $(t'e_0^b)(te_0)=(te_0)(t'e_0^b)$ which gives $t't=tt'$ when restricted to $B$. Thus $t'$ commutes with every element of $T$, and since $T$ is maximal, so $t'\in T$, and so $y=t'e_0^b \in \tilde{T}$. This implies $\tilde{T}$ is maximal $R$-clique.

Conversely, let $\tilde{T}$ be a maximal $R$-clique in $C$ containing $e=e_1e''e_0$. Then by previous claim, $\tilde{T}\subseteq \{\sigma'e_0^s\;; \sigma'\in C'\cap C_{S_{n-\lambda_0}}(e_1e''), (s,\lambda_0)=1 \}$. We construct $T=\{ t \in C'\;; te_0^s \in \tilde{T}, {\rm gcd}(s,\lambda_0)=1\}$ then $e_1e''\in T$. Now $T$ can be proved to be a maximal $R$-clique in $C'$ using similar arguments. Thus $|T|=m$ if and only if $|\tilde{T}|=\phi(\lambda_0)m$.

\end{proof}

\begin{theorem}
Let $C$ be a conjugacy class of cycle type $1^{m_ 1}\lambda_2\dots \lambda_k\lambda_0$, where $1 < \lambda_2 < \dots < \lambda_k,\lambda_0>1$, and $m_1<\lambda_0$ then a maximal $R$-clique in $C$ is of size $\phi(\lambda_0)m$, where $m$ is the size of a maximal $R$-clique in the conjugacy class of cycle type $1^{m_ 1}\lambda_2\dots\lambda_k$ in $S_{n-\lambda_0}$
\end{theorem}

\begin{proof}
Both claims in the proof of Theorem \ref{extendfamily} hold for this conjugacy class as well. For the first claim, $1<d<\lambda_0$ is not possible because then $e_0^s$ gives at least two cycles of length $\frac{\lambda_0}{d}>1$, which is not possible. The second claim follows similarly.
\end{proof}

\section{A unique maximal $R$-clique in ${\rm Conj}(S_n,C)$}\label{sec.4}

Let $C$ be a conjugacy class in $S_n$ and let $x\in C$. Write $x=e_1e_2\dots e_t$ with $|e_i|>1$, i.e., by ignoring fixed points. We note that every $R$-clique containing $x$ is a subset of $C \cap C_{S_n}(x)$. Moreover, there is a natural subset which is an $R$-clique. We define it below.
\[ P(x)= \{ e_1^{s_1}e_{2}^{s_2}\dots e_{t}^{s_t}\;| \;{\rm gcd}(s_i,|e_i|)=1 \text{ for all } 1\leq i\leq t  \}\]

\begin{example}
Let $x=(1,2,3)(4,5,6,7) \in S_7$ then we have 
\[ P(x)=\{ (1,2,3)(4,5,6,7),(1,2,3)(4,7,6,5),(1,3,2)(4,5,6,7),(1,3,2)(4,7,6,5) \}\]
\end{example}

Clearly, all elements of $P(x)$ pairwise commute. We now have the following result on the maximality of $P(x)$ for conjugacy classes.

\begin{theorem}\label{ThPxMax}
Let $C$ be a conjugacy class of $S_n$ for partition $\lambda=1^{m_1}\lambda_2^{m_2} \lambda_3^{m_3}\dots\lambda_k^{m_k}$ with $d={\rm min}\{\lambda_i>1\;|\; m_i>0 \}$. Let $x\in C$, and $m(2)$ denotes the multiplicity of $2$, then $P(x)$ is a maximal $R$-clique if and only if $m(2)\leq 1$ and $m_1<d$.
\end{theorem}

\begin{proof}
For the forward direction, let $P(x)$ be a maximal $R$-clique containing $x$. If $m(2)\geq 2$, then let $x=(a,b)(c,d)x'$ and $y=(a,c)(b,d)x'$. Now $(a,b)(c,d)$ commutes with $(a,c)(b,d)$. So $y$ commutes with all elements of $P(x)$ and $y\not \in P(x)$, which is a contradiction. Hence $m(2)<2$. Now if $m_1\geq d$ then let $y=x\sigma^{-1}\sigma'$, where $\sigma$ is a $d$-cycle of $x$ and $\sigma'$ is a $d$-cycle constructed by choosing $d$-many fixed points of $x$. Then $y\in C$, $y\not \in P(x)$ and $y$ commutes with all elements of $P(x)$, which is a contradiction. Hence $m_1<d$.

Conversely, let $y\in C\cap C_{S_n}(x)$ commute with $P(x)$. Let $F$ be the set of fixed points of $x$. Then $y\in C_{S_n}(x)$ gives $y(F)=F$. Further, $y\in C$ gives $y(a)=a$ for all $a\in F$ because if not, then that will give a nontrivial cycle in $y$ of length $<d$, which is not possible.
Let $(a,b)$ be the unique $2$-cycle in $x$. Then $y\in C_{S_n}(x)$ gives $y(\{a,b\})=\{a,b\}$. Now $y(a)=a$ is not possible, so $y(a)=b,y(b)=a$, i.e. $(a,b)$ is the $2$-cycle in $y$.

Now let $e_m$ be $\lambda_i$-cycle of $x$, with $\lambda_i \geq 3$. We show that if $a \in {\rm supp}(e_m)$, then $y(a) \in {\rm supp}(e_m)$. Suppose $y(a) \notin {\rm supp}(e_m)$ and $y(a) \in{\rm supp}(e_p)$ for $p \neq m$. Let $z \in P(x)$ such that the power of $e_m$ in $z$ is 1, and the power of $e_p$ in $z$ is $e_p^u$, where $u \geq 2$ and $(u, |e_p|) = 1$. Then $z(a) = e_m(a) = x(a)$, and $zy(a) = e_p^u(y(a)) \neq e_p(y(a)) = xy(a)$. Now, since $y$ commutes with $z$, we have $zy(a)=yz(a) = yx(a) = xy(a)$ and get a contradiction. Thus $y(a) \in {\rm supp}(e_m)$. Now, since $y|_{{\rm supp}(e_m)} \in C_{S_{\lambda_i}}(e_m)$ and $y|_{{\rm supp}(e_m)}$ is conjugate to $e_m$, so we get $y|_{{\rm supp}(e_m)} = e_m^u$, where $(u, \lambda_i)=1$. Thus $y \in P(x)$.

\end{proof}

\begin{theorem}
Let $x\in S_n$ and $C$ be its conjugacy class. Then $P(x)$ is unique maximal $R-$clique containing $x$ if and only if $P(x)=C \cap C_{S_n}(x)$.
\end{theorem}

\begin{proof}

For forward direction, let $y\in C \cap C_{S_n}(x)$. Then $\{x,y\}$ is an $R$-clique. The set $\{x,y\}$ can be extended to a maximal $R$-clique, call it $S$. Now, the uniqueness implies that $S=P(x)$, and so $y \in P(x)$. Thus $C \cap C_{S_n}(x) \subseteq P(x).$ Hence $P(x)=C\cap C_{S_n}(x)$.

For converse direction, any $R$-clique containing $x$ is a subset of $C \cap C_{S_n}(x)$. Thus $P(x)=C\cap C_{S_n}(x)$ implies $P(x)$ is a unique maximal $R$-clique containing $x$.
\end{proof}

Now we identify conjugacy classes of $S_n$ for which $P(x)$ is the unique maximal $R$-clique containing $x$. Let cycle type of $x\in S_n$ be $\lambda_1^{m_1}\lambda_2^{m_2}\dots \lambda_k^{m_k},$ and $x=x_1x_2\dots x_k,$ where each $x_s$ is product of $m_s$ cycles of length $\lambda_s$. Then we know that (see \cite[{\nopp 4.1.19}]{JamesKerber}),
$$C_{S_n}(x)\cong  \prod_{s=1}^k C_{S_{m_s \lambda_s}} (x_s)$$
where $S_{m_s\lambda_s}$ is the subgroup of $S_n$ defined on the support of $x_s$ and $C_{S_{m_s \lambda_s}} (x_s) \cong C_{\lambda_s} \wr S_{m_s}$. The following lemma aims to understand the cycle type of all elements in $C_{S_n}(x)$.

\begin{lemma}\label{ctypecent}
Let $x\in S_n$ of cycle type $\lambda_1^{m_1}\lambda_2^{m_2}\dots \lambda_k^{m_k}$. Let $f_{\pi_s} \in C_{\lambda_s} \wr S_{m_s}, 1\leq s\leq k $. Let $t_1^{\alpha_1} t_2^{\alpha_2}\dots t_l^{\alpha_l}$ be the cycle type of $\pi_s$ in $S_{m_s}$. Then the cycle type of $f_\pi \in C_{S_n}(x)$ on the union of points of all $\lambda_s$-cycles is the following.

for $1\leq i\leq l$ and $1\leq j\leq \alpha_i$, $f_\pi$ has ${\rm gcd}(d_{s,t_i,j}, \lambda_s)$ disjoint cycles, each of length $\frac{\lambda_s t_i}{{\rm gcd}(d_{s,t_i,j}, \lambda_s)},$ where $d_{s,t_i,j}\in \{0,1,\dots, \lambda_s-1\}$.
\end{lemma}

\begin{proof}
Let $f_{\pi_s}=(a^{d_1}, a^{d_2}, \dots, a^{d_{m_s}}, \pi_s)\in  C_{\lambda_s} \wr S_{m_s}$. We know that  $C_{\lambda_s} \wr S_{m_s}= (C_{\lambda_s})^{m_s} \rtimes S_{m_s}$, where the $r$th copy of $C_{\lambda_s}$ in the direct product $(C_{\lambda_s})^{m_s}$ corresponds to the cyclic group generated by $r$th $\lambda_s$-cycle and $\pi_s \in S_{m_s}$ corresponds with the permutation on the set of all $\lambda_s$-cycles of $x$. We denote a $t$-cycle in $\pi_s$ as $(1,2,\dots,t)$ to simplify notation.  Then the element $f_{\pi_s}$ permutes points of $\lambda_s$-cycles with a shift of $d_i \in \mathbb Z_{\lambda_s} $ for $1\leq i \leq t$ in the following sequence:
\[ e_1 \to e_2 \to \dots \to e_t \to e_1\]

with $e_i=(a_{i,0}, a_{i,1}, \dots, a_{i,\lambda_s-1})$ and $f_\pi(a_{i,j})= a_{i+1, j+d_{i+1}}$ for all $1\leq i \leq t, $ and $0\leq j \leq \lambda_s-1$ where the first and second indices are modulo $t,\lambda_s$ respectively. 

This group action of $C_{\lambda_s} \wr S_{m_s} $ on the set of all points in all $\lambda_s$-cycles is a faithful group action, and thus, it gives an embedding of $C_{\lambda_s} \wr S_{m_s}$ into $S_{\lambda_sm_s}$. We have $f_{\pi}x(a_{i,j})= f_\pi(a_{i,j+1})=a_{i+1,j+1+d_{i+1}}$ and $xf_\pi(a_{i,j})=x(a_{i+1,j+d_{i+1}})=a_{i+1,j+d_{i+1}+1}$. Thus $f_\pi$ commutes with $x$ restricted to all $\lambda_s$-cycles. Furthermore, we get $f_\pi^t(a_{i,j})=a_{i,j+d}$, where $d =\sum_{i=1}^t d_i \pmod  {\lambda_s}$, and $1\leq i \leq t$.

This implies that $f_\pi^t$ maps the support of cycle $e_i$ to the support of $e_i$ for all  $1\leq i \leq t$. This implies that $f_\pi^t$ restricted on $A=\{ a_{i,j}\;|\;1\leq i \leq t, 0\leq j \leq \lambda_s-1 \}$ is $e_1^{d} e_2^{d}\dots e_t^{d}$. Moreover, the action of $\langle f_\pi^t \rangle $ on the set $A$ has $t\cdot {\rm gcd}(d, \lambda_s)$ orbits, each of length $\frac{\lambda_s}{{\rm gcd}(d, \lambda_s)}.$ We denote the orbit of $a_{i,j}$ under this action by $\mathcal{O}^{f_\pi^t}(a_{i,j})$.

Now, we consider the action of $\langle f_\pi \rangle $ on the set $A$. The orbit of $a_{i,j}$ for this action is $\mathcal{O}^{f_\pi}(a_{i,j}) = \bigcup_{p=0}^{t-1} \mathcal{O}^{f_\pi^t}({f^{p}_\pi}(a_{i,j}))$. This implies the action of $\langle f_\pi \rangle$ on the set $A$ has ${\rm gcd}(d, \lambda_s)$ orbits, each of length $\frac{\lambda_s t}{{\rm gcd}(d, \lambda_s)}$.

Similar to above $d$, for every cycle of length $t_i,1\leq i\leq l$ of $\pi_s$, we obtain $d_{s,t_i,j}\in \{0,1,\dots, \lambda_s-1\}$ for each $1\leq j\leq \alpha_i$, and corresponding to every such cycle, $f_\pi \in S_n$ contains ${\rm gcd}(d_{s,t_i,j}, \lambda_s)$ cycles, each of length $\frac{\lambda_s t_i}{{\rm gcd}(d_{s,t_i,j}, \lambda_s)}$.
\end{proof}

The following example illustrates Lemma \ref{ctypecent}.

\begin{example}
Let $x=(1,2,3)(4,5,6)\in S_6,$ and $f_{(1,2)}= (a,a^2, (1,2)) \in  C_3 \wr S_2 \cong C_{S_6}(x) $ where $C_3= \langle ~a ~|~a^3=1\rangle, e_1=(1,2,3), e_2=(4,5,6)$. Then $f_{(1,2)}^2$ is trivial. We compute $f_{(1,2)}=(16)(24)(35)$ as an element of $S_6.$ For another example consider $f_{(1,2)}= (1,a^2, (1,2))\in C_3 \wr S_2$. Then $f_{(1,2)}^{2} = (a^2, a^2, (1)),$ which is same as $(1,3,2)(4,6,5)$ as an elements of $S_6.$ We compute $f_{(1,2)} = (1,6,3,5,2,4).$ 
\end{example}

\begin{remark}\label{cycle_type_in_P(x)}
Let $x\in S_n$ with partition type $\lambda_1^{m_1}\lambda_2^{m_2}\dots \lambda_k^{m_k}$, and $\pi_s\in S_{m_s}$ be the permutation in $f_{\pi_s}$, then by using Lemma \ref{ctypecent}, and definition of $P(x)$, we get that $f_\pi \in P(x)$ if and only if for every $1\leq s\leq k$, the cycle type of $\pi_s$ is $1^{m_s}$ and ${\rm gcd}(d_{s,1,j},\lambda_s)=1$ for all $1\leq j\leq m_s$.
\end{remark}

\begin{theorem}
Let $x\in S_n$ of cycle type $\lambda_1^{m_1}\lambda_2^{m_2}\dots \lambda_k^{m_k},\lambda_1=1$ and $C$ be its conjugacy class. Let $\Lambda=\{\lambda_1,\lambda_2,\dots,\lambda_k\}$ and $p_{\lambda_i}$ be the smallest prime divisor of $\lambda_i>1$. Then $P(x)=C \cap C_{S_n}(x)$ if and only if  $m_i<p_{\lambda_i}$ for all $2\leq i\leq k$, and $m_i<{\rm min}\{ \frac{\lambda}{\lambda_i}\;;\lambda\in \Lambda,\lambda_i<\lambda,\lambda_i\mid \lambda\}$ for all $1\leq i\leq k$.
\end{theorem}

\begin{proof}

We begin with the proof of the forward direction. On contrary, assume $m_s \geq p_{\lambda_s}$, for some $\lambda_s>1$, then we construct $f_\pi\in C_{S_n}(x)$ such that it permutes the points of $p_{\lambda_s}$ many $\lambda_s$-cycles in $x$ in the following way and keep the remaining cycles in $f_\pi$ same as in $x$.
\[ e_1 \to e_2 \to \dots \to e_{p_{\lambda_s}} \to e_1 \]

with taking $d_1=d_2=\dots=d_{p_{\lambda_s}-1}=0, d_{p_{\lambda_s}}=p_{\lambda_s}$.
Then the cycle type of $\pi_s$ is $1^{m_s-p_{\lambda_s}} p_{\lambda_s}.$ Using the same notations as in Lemma \ref{ctypecent}, we have $d_{s,1,j}=1$ for all $1\leq j \leq {m_
s-p_{\lambda_s}},$ and $d_{s,p_{\lambda_s},1}=p_{\lambda_s},$ then the Lemma \ref{ctypecent} implies that $f_\pi\in C$. Using Remark \ref{cycle_type_in_P(x)}, we get $f_\pi\notin P(x).$ 

Next, on contrary assume for some particular $s,t$ that $m_s\geq \frac{\lambda_t}{\lambda_s}$ for some $ \lambda_s<\lambda_t, \lambda_s\mid \lambda_t.$ Let $\alpha=\frac{\lambda_j}{\lambda_i}$. We construct $f_{\pi} \in C_{S_n}(x)$ such that it has same cycles as in $x$, except for one $\lambda_t$-cycle and $\alpha$ many $\lambda_s$-cycles. Pick that one $\lambda_t$-cycle $(a_0,a_1,\dots,a_{\lambda_t-1})$ of $x$ and take $\pi_t=1^{m_t}$, and $f_{\pi}(a_i)= a_{i+\alpha}$. This gives $\alpha$ many $\lambda_s$ cycles in $f_\pi$. Now for $\alpha$ many $\lambda_s$-cycles of $x$, take cycle in ${\pi_t}$ as $(1,2,\dots,\alpha)$ permuting the cycles in following way.   \[ e_1 \to e_2 \to \dots \to e_\alpha \to e_1\]

by taking $e_i=(a_{i,0},a_{i,1},\dots,a_{i,\lambda_s-1})$, $f_\pi(a_{i,j})=a_{i+1,j}$ for $1\leq i<\alpha$ and $f_{\pi}(a_{a,j})=a_{1,j+1}$ for $0\leq j\leq \lambda_s-1$. This produces one $\lambda_t$ cycle in $f_{\pi}$ using Lemma \ref{ctypecent}. Thus $f_\pi \in C$ but $f_{\pi} \not \in P(x)$.

For converse direction, we have $P(x) \subseteq C\cap C_{S_n}(x)$ by definition of $P(x)$. Now we prove the other inclusion. Let $x=x_1x_2\dots x_k,$ where each $x_s$ is a product of $m_s$ cycles of length $\lambda_s$. We know that
$$C_{S_n}(x)= \prod_{s=1}^k C_{S_{m_s \lambda_s}} (x_s),$$
where $S_{m_s\lambda_s}$ is subgroup of $S_n$ defined on the points in $x_s$. Let $f_\pi\in C_{S_n}(x),$ and $f_{\pi}= f_{\pi_1}f_{\pi_2}\dots f_{\pi_k},$ $f_{\pi_s} \in C_{S_{m_s \lambda_s}} (x_s)$ for $1\leq s \leq k.$ Let $\pi_s \in S_{m_s}$ be the permutation in $f_{\pi_s}$ with cycle type $t_1^{\alpha_1}t_2^{\alpha_2}\dots t_l^{\alpha_l}$. Now for $1\leq j\leq \alpha_i$, let $d_{s,i,j}\in \{0, 1, 2, \dots, \lambda_s-1\},$ and  $g={\rm gcd}(d_{s,i,j},\lambda_s)$. Then by Lemma \ref{ctypecent}, the points corresponding to $t_i$-cycle give $g$ many $\lambda_st_i/g$-cycles in $f_{\pi} \in S_n$. We note that $t_i\leq m_s$. 

We now work under assumptions $m_s<p_{\lambda_s}$ and $m_s<{\rm min}\{ \frac{\lambda}{\lambda_s}\;;\lambda\in \Lambda,\lambda_s<\lambda,\lambda_s\mid \lambda\}.$ We have the following cases:

\textbf{Case i}. $g=1$. If $t_i>1$, then it correspond to $\lambda_st_i$-cycle in $f_\pi$. Since $f_\pi \in C$, so $\lambda_st_i \in \Lambda$. Now the second assumption condition gives $m_s<\frac{\lambda_st_i}{\lambda_s}=t_i$, which contradicts $t_i\leq m_s$. Thus, we can only have $t_i=1$, and it corresponds to a $\lambda_s$-cycle in $f_\pi \in S_n$.
Hence, for $g=1$ cases, a point lies in cycles of the same length in both $x$ and $f_\pi$.

\textbf{Case ii}. $g>1$. Then $\lambda_s>1$. We have $t_i\leq m_s$ and $p_{\lambda_s}\leq g$ and first assumption condition is $m_s< p_{\lambda_s}$. This gives us $t_i\leq m_s<p_{\lambda_s}\leq g$, in particular $t_i<g$. Thus $\frac{\lambda_st_i}{g}<\lambda_s$ and so in $f_\pi$, a point lies in a cycle of length strictly less than that of the corresponding cycle in $x$. Together with the conclusion of case (i) and the fact that $f_\pi \in C$, this cannot happen. 

Therefore, only possibility is that and $t_i=1$ and so $\pi_s=1^{m_s}$ and ${\rm gcd}(d_{s,t_i,j},\lambda_s)=1$ for all $1\leq s\leq k, 1\leq j\leq m_s$. Now using Remark \ref{cycle_type_in_P(x)}, this implies that $f_\pi \in P(x)$ and so $P(x)=C \cap C_{S_n}(x)$.

\end{proof}

Now, we partially resolve problem (4) by proving that for the connected ${\rm Conj}(S_n,C)$ with $P(x)$ as the unique maximal $R$-clique, we always have $|P(x)|<\frac{|C|}{3}$.

\begin{theorem}\label{ratio}
Let $C$ be the conjugacy class of $x\in S_n, n\geq 5$ of partition $\lambda_1^{m_1}\lambda_2^{m_2}\dots \lambda_k^{m_k},\lambda_1=1$ such that $P(x)$ is maximal $R$-clique. Then $\frac{|P(x)|}{|C|}\leq 1/6$.
\end{theorem}

\begin{proof}
We have $|P(x)|= \prod\limits_{i=1}^{k} \phi(\lambda_i)^{m_i}$ and $|C|= \frac{n!}{\prod\limits_{i=1}^{k} \lambda_i^{m_i} m_i! }$. Putting $D= \frac{n!}{\prod\limits_{i=1}^{k} (\lambda_i!)^{m_i} m_i! }$, we get \[ \frac{|P(x)|}{|C|}= \frac{1}{D} \prod\limits_{i=1}^{k} \left( \frac{\phi(\lambda_i)}{(\lambda_i-1)!} \right)^{m_i}\] 
Since $D$ is the number of ways to partition set $\{1,2,\dots,n\}$ into $m_i$ many support sets each of size $\lambda_i$ so $D\geq 1$.

Since $\phi(\lambda_i)\leq \lambda_i-1$ for $\lambda_i>1$, we have $\frac{\phi(\lambda_i)}{(\lambda_i-1)!} \leq \frac{1}{(\lambda_i-2)!}$, so if some $\lambda_i=5$, then $\frac{|P(x)|}{|C|}\leq \frac{1}{6}$.
If some $\lambda_i=4$ with multiplicity $\geq 2$, then we have $\left( \frac{\phi(4)}{(4-1)!} \right)^2=\frac{1}{9}$, so $\frac{|P(x)|}{|C|}< \frac{1}{6}$. If $\lambda_i=4$ has multiplicity $1$, then $D\geq \binom{n}{4}\geq 5$, so $\frac{|P(x)|}{|C|}\leq \frac{1}{5}\frac{\phi(4)}{(4-1)!}< \frac{1}{6}$.

Now, let $x$ be an element of conjugacy class $C$, having cycle type $1^{m_1}2^{m_2}3^{m_3}, m_3\geq 1$. Then we have $ \prod\limits_{i=1}^{k} \left( \frac{\phi(\lambda_i)}{(\lambda_i-1)!} \right)^{m_i} = \left( \frac{\phi(1)}{0!} \right)^{m_1}\left( \frac{\phi(2)}{1!} \right)^{m_2}\left( \frac{\phi(3)}{2!} \right)^{m_2} = 1 \times 1 \times \left(\frac{2}{2}\right)^{m_3} = 1$ and so $\frac{|P(x)|}{|C|} = \frac{1}{D}$.

We claim $m_3D \geq {n\choose 3}$. As we have, $$\frac{m_3D}{{n\choose 3}} = \frac{m_3 \times n!}{m_1!2^{m_2}m_2!3!^{m_3}m_3!}\times \frac{3!(n-3)!}{n!} = \frac{(n-3)! }{m_1!2^{m_2}m_2!3!^{m_3-1}(m_3-1)!} \geq 1 $$ as the last expression represents the number of ways to partition a set of size $n-3$ into $m_1$ singletons, $m_2$ subsets of size 2 each and $m_3-1$ subsets of size 3 each. Moreover, we have $m_3\leq n/3$. This gives us
$D \geq \frac{{n\choose 3}}{m_3} = \frac{n(n-1)(n-2)}{6m_3} \geq \frac{(n-1)(n-2)}{2} \geq 6$. Hence $\frac{|P(x)|}{|C|}\leq \frac{1}{6}$.

\end{proof}

\begin{remark}
We note that there are conjugacy classes $C$, in Theorem \ref{ratio}, such that the ratio $\frac{|P(x)|}{|C|}$ can be made arbitrarily small. For example, consider the conjugacy class $C$ with class type $1(n-1),$ then $|P(x)|=\phi(n-1),$ and $|C|=n.(n-2)!.$ Therefore
$$\frac{|P(x)|}{|C|}=\frac{\phi(n-1)}{n.(n-2)!}\leq \frac{n-1}{n.(n-2)!}<\frac{1}{(n-2)!}.$$
Now, for a given $\varepsilon>0$, we can choose this $C$ in $S_N$, where $N$ is such that $\frac{1}{(N-2)!}<\epsilon.$
\end{remark}

\medskip \noindent \textbf{Acknowledgments.}
The third-named author acknowledges the support of the IISER Mohali institute postdoctoral fellowship during this work.